\documentclass[12pt, oneside]{amsart}
\usepackage{amssymb}  
\usepackage{amsmath} 
\usepackage{amsthm}  
\usepackage{graphicx}
\usepackage{color}

\usepackage[utf8]{inputenc}
\usepackage[english]{babel}
\usepackage{cite, verbatim}
\usepackage{hyperref}

\newtheorem{theorem}{Theorem}

\newtheorem{lemma}{Lemma}

\numberwithin{lemma}{section}
\numberwithin{proposition}{section}

\newcommand{\Aut}{\operatorname{Aut}}

\newcommand{\Soc}{\operatorname{Soc}}

\newcommand{\diag}{\operatorname{diag}}

\begin{document}

\title[On recognition by spectrum for almost simple groups]{On recognition by spectrum for almost simple groups with abelian Sylow 2-subgroups}

\author{M.\,A.\,Grechkoseeva and  A.\,V.\,Vasil'ev}

\address{Sobolev Institute of Mathematics, Novosibirsk, Russia}
\email{grechkoseeva@gmail.com}
\email{vasand@math.nsc.ru}

\thanks{The study was carried out within the framework of the state contract of the Sobolev Institute of Mathematics (project FWNF-2026-0017).}

\begin{abstract} 
The spectrum of a finite group is the set of orders of its elements. Suppose that $H$ is an almost simple group with abelian Sylow 2-subgroups and $L$ is the socle of~$H$. We prove that $H$ is uniquely determined by its spectrum if $L={}^2G_2(q)$, $q>3$; or $L=L_2(q)$, $q>2$ is even and $H\neq \Aut L_2(8)$; or $L=L_2(q)$, $q>3$ is a power of $3$ and $|H:L|$ is coprime to $3$. We show that the excluded groups are indeed exceptions: if $H=\Aut L_2(8)$, or $L=L_2(q)$, $q>3$ is a power of $3$ and $3$ divides $|H:L|$, then 
there are infinitely many finite groups having the same spectrum as $H$.

\noindent\textsc{Keywords:} almost  simple group, recognition by spectrum, 
small Ree group

\noindent\textsc{MSC:} 20D60, 20D06.
 \end{abstract}

\maketitle

\hfill {\emph{\small Dedicated to L.\,S.\,Kazarin  on the occasion of his 80th birthday}}

\section*{Introduction}

Given a finite group $G$, the {\em spectrum} $\omega(G)$ is the set of the orders of elements of $G$. This set is closed under taking divisors and therefore is uniquely determined by the subset $\mu(G)$ consisting of numbers that are maximal with respect to divisibility. A~group $H$ is {\em isospectral} to $G$ if $\omega(H)=\omega(G)$, and $h(G)$ denotes the number of pairwise nonisomorphic finite groups  isospectral to $G$.  We say that the problem of recognition by spectrum (or, briefly, the recognition problem) is solved for a group $G$ if $h(G)$ is known and either $h(G)=\infty$, or all finite groups isospectral to $G$ are determined. See  \cite{23Survey} for a recent survey on this problem. 

If $h(G)=\infty$, then we say that $G$ is unrecognizable by spectrum. By \cite{12MazShi.t}, a finite group $G$ is unrecognizable if and only if $G$ is isospectral to a group having a~nontrivial normal abelian subgroup. In particular, every group with nontrivial solvable radical is unrecognizable, and so the recognition problem is of interest only for groups of the following structure: 
\begin{equation}\label{eq:structure}
L_1\times L_2\times \dots\times L_k=\operatorname{Soc}(G)\leq G\leq \operatorname{Aut} (L_1\times L_2\times \dots\times L_k), 
\end{equation}
where $L_1$, $L_2$,\dots, $L_k$ are nonabelian simple groups. As usual, $\operatorname{Soc}(G)$ is the socle of $G$, the subgroup generated by all minimal normal subgroups of~$G$.

Recently, the recognition problem was solved for all nonabelian simple groups (see \cite{26GSV_fin_arxiv}), and the focus has now shifted to direct  powers of simple groups and almost simple groups, that is, to the case when either $L_1\simeq L_2\simeq \dots\simeq L_k$ and $\Soc(G)=G$,  or $k=1$ in \eqref{eq:structure}.

Continuing the investigations in~\cite{93BrShi,25LMVW, 25GrVas.t}, we consider the problem of recognition by spectrum for finite groups with abelian Sylow $2$-subgroups. The structure of an arbitrary finite group with abelian Sylow $2$-subgroups was described by J.~H. Walter in \cite{69Wal}. In particular, if such a group $G$ satisfies \eqref{eq:structure}, then $|G:\operatorname{Soc}(G)|$ is odd and every $L_i$ is a~small Ree group $^2G_2(q)$, or the sporadic Janko group~$J_1$, or a~$2$-dimensional linear group $L_2(q)$, where $q$ is even or $q\equiv 3,5\pmod 8$.

The present paper is concerned with almost simple groups having abelian Sylow 2-subgroups. By Walter's result, these are groups $H$ such that $L=\Soc(H)$ is  one of the aforementioned simple groups and $|H:\Soc(H)|$ is odd. By \cite{93BrShi}, if $H=L$, then $H$ is uniquely determined by its spectrum, so we may assume that $H>L$, in particular, $L\neq J_1$ as $\Aut J_1=J_1$. Recall that the group $^2G_2(q)$ is defined only for $q=3^\alpha$, $\alpha$ odd, and that $^2G_2(q)$ and $L_2(q)$ are simple exactly when $q>3$. Also note that $\Aut L_2(8)\simeq{}^2G_2(3)$.

We completely solve the recognition problem in the case when $\Soc(H)$ is a group over a~field of characteristic $2$ or $3$, that is, one of $^2G_2(3^\alpha)$, or $L_2(2^\alpha)$, or $L_2(3^\alpha)$. Note $\alpha$ must be odd in the last case as  $3^2\equiv 1\pmod 8$.

\begin{theorem}\label{t:rec} Let $L$ be one of the simple groups ${}^2G_2(3^\alpha)$, $\alpha\geq 3$ is odd, $L_2(2^\alpha)$, $\alpha\geq 2$, $\alpha\neq 3$, or $L_2(3^\alpha)$, $\alpha\geq 3$ is odd. Suppose that $L\leq H\leq \Aut L$ and $|H:L|$ is odd. Also suppose that $|H:L|$ is coprime to $3$ when $L=L_2(3^\alpha)$. If $G$ is a finite group such that $\omega(G)=\omega(H)$, then $G\simeq H$. 
\end{theorem}

\begin{theorem}\label{t:L23}
Let $L=L_2(3^\alpha)$, where $\alpha\geq 3$ is odd. Suppose that $L\leq H_0\leq H\leq \Aut L$,  $|H:L|$ is odd and $|H:H_0|=3$. Then $\omega(H)=\omega(U\rtimes H_0)$ for some nontrivial $3$\nobreakdash-group~$U$. In particular, there are infinitely many pairwise nonisomorphic finite groups $G$ such that  $\omega(G)=\omega(H)$.
\end{theorem}

\begin{theorem}\label{t:l28}
There is a solvable group $G$ such that $\omega(G)=\omega(\Aut L_2(8))$. In particular, there are infinitely many pairwise nonisomorphic finite groups $G$ with $\omega(G)=\omega(\Aut L_2(8))$.
\end{theorem}

Note that $\mu(\Aut L_2(8))=\{6,7,9\}$, so Theorem \ref{t:l28} is a corollary of the following result.

\begin{theorem}\label{t:solv} Suppose that $p$ and $r$ are odd primes such that $r>p$ and the multiplicative order $m$ of $p$ modulo $r$ is even. Then there is a solvable group $G$ such that $\mu(G)=\{p^2,r, 2^tp\}$, where $2^t$ is the highest power of $2$ dividing $m$.
\end{theorem}

Indeed, if in Theorem \ref{t:solv}, we take $p=3$ and $r=7$, then $m=6$ and $\mu(G)=\{9,7,6\}$. 
Another corollary of Theorem \ref{t:solv} is an example of a solvable group isospectral to the simple symplectic group $S_4(3)$: if $p=3$ and $r=5$, then $m=4$, and $\mu(G)=\{9,5,12\}=\mu(S_4(3))$. This provides another proof of \cite[Theorem 1]{10Zav.t}.

The paper is organized as follows. In Section \ref{s:prel}, we collect necessary notation and lemmas,  including information about the spectra of almost simple groups in question. Sections \ref{s:rec}, \ref{s:char3} and  \ref{s:solv} contain the proofs of Theorems \ref{t:rec}, \ref{t:L23} and \ref{t:solv}, respectively.


\section{Preliminaries}\label{s:prel}

Given nonzero integers $a$ and $b$, we write $(a,b)$ for the greatest common divisor of $a$ and $b$. Also $\pi(a)$ denotes the set of prime divisors of $a$. If $r$ is a prime, then $(a)_r$ denotes the highest power of $r$ dividing $a$ and $(a)_{r'}=a/(a)_r$. If $r$ is odd and coprime to $a$, then $e(r, a)$ is the multiplicative order of $a$ modulo $r$.  For odd  $a$, define $e(2, a) = 1$ if $a\equiv 1\pmod 4$ and $e(2, a) =2$ if $a\equiv 3\pmod 4$. 

The following lemma is well known. 

\begin{lemma} \label{l:r-parts} Let $a, i,j$ be integers, $a>1$ and $i,j>0$. Then the following hold:
\begin{enumerate}
 \item[{\rm (a)}] $(a^i-1,a^j-1)=a^{(i,j)}-1$;
 \item[{\rm (b)}] $(a^i-1,a^j+1)$ is equal to $(2,a-1)$ if $(i)_2\leq (j)_2$ and $a^{(i,j)}+1$ otherwise;
 \item[{\rm (c)}] If an odd prime $r$ divides $a-1$, then $(a^i-1)_r=(i)_r(a-1)_r$.
\end{enumerate}
\end{lemma}

Let $a$ and $i$ be integers with $|a|>1$ and $i\geq 1$. A prime $r$  is called a \emph{primitive prime divisor} of $a^i-1$ if $e(r,a)=i$.  The set of all primitive prime divisors of $a^i-1$ is denoted by $R_i(a)$ and $r_i(a)$ stands for some element of $R_i(a)$ if it is not empty. By Fermat's little theorem, it follows that every odd $r\in R_i(a)$ is congruent to $1$ modulo $i$, so $r=ki+1$ for some positive integer $k$. We will use this fact repeatedly without explanation. The existence of primitive prime divisors for almost all pairs $i$ and $a$ was proved by Bang~\cite{86Bang} and Zsigmondy~\cite{Zs}.

\begin{lemma}[Bang--Zsigmondy]\label{l:bz}
Let $a$ and $i$ be integers such that $|a| > 1$ and $i\geq 1$.  If $R_i(a)= \varnothing$, then the pair $(i,a)$ is one of  $(1, 2),(1, 3),(6, 2)$, $(2, -2),(2, -3),(3, -2)$.
\end{lemma}




The following is a variation of the Bang--Zsigmondy theorem related to the small Ree groups. 

\begin{lemma}\label{l:bzsr}
Let $\alpha\geq 3$ be an odd integer, $q=3^\alpha$ and $\varepsilon\in\{+,-\}$. Then $$\pi(q+\varepsilon\sqrt{3q}+1)\cap R_{6\alpha}(3)\neq \varnothing.$$
\end{lemma}

\begin{proof}
See \cite[Theorem 2]{23Gre.t}. 
\end{proof}

\begin{lemma}\label{l:another}
Let $\alpha\geq 6$ be an integer divisible by $3$, $p$ a prime and $i\in\{1,2\}$. If $r_{i\alpha/3}(p)$ divides $\alpha$, then $i=1$ and $\alpha=6$. 
\end{lemma}

\begin{proof}
Assume the opposite. Then $i\alpha/3>2$, so $r=r_{i\alpha/3}(p)$ is odd and $r=ki\alpha/3+1$ for some $k$.  Since $r>\alpha/3$, it follows that $r=\alpha/2$ or $r=\alpha$. In the first case, $(3-2ki)\alpha=6$, whence $ki=1$ and $\alpha=6$. In the second case, $(3-ki)\alpha=3$, a contradiction.
\end{proof}

If $G$ is a finite group, we write $O_{r'}(G)$ for the largest normal $r'$-subgroup of $G$. Also $O^{r'}(G)$ and $O^{r}(G)$ denote the smallest normal subgroup of $G$ for which the quotient is an $r'$\nobreakdash-group or $r$-group, respectively.

As mentioned in the introduction, the structure of finite groups with abelian Sylow $2$-subgroups  were described (up to some details covered only by the classification of finite simple groups) in~\cite{69Wal}.

\begin{lemma}\label{l:WalSimple}  If $G$ is a nonabelian simple group with an abelian Sylow $2$-subgroup $S$, then $S$ is elementary abelian and $G$ is one of the following groups:
\begin{enumerate}
\item the linear groups $L_2(q)$,  $q>3$, $q\equiv 3, 5 \pmod{8}$ or $q=2^\alpha$;
\item the small Ree groups $^2G_2(q)$,  $q=3^\alpha$,  $\alpha\geq 3$ is odd;
\item the sporadic Janko group $J_1$.
\end{enumerate}
\end{lemma}

\begin{lemma}\label{l:Walter}{\em\cite[Theorem~I]{69Wal}} If $G$ is a finite group with abelian Sylow $2$-subgroups, then the group $O^{2'}(G/O_{2'}(G))$ is a direct product of an abelian $2$-group and some nonabelian simple groups listed in Lemma~{\em\ref{l:WalSimple}}.
\end{lemma}

 The prime graph $GK(G)$ of a finite group $G$ is the graph with vertex set $\pi(G)$ in which two primes $r$ and $s$ are adjacent if and only if $r\neq s$ and $rs\in\omega(G)$. By $t(G)$ we denote the maximal size of a coclique in $GK(G)$. Similarly, by $t(2,G)$ we denote the maximal size of a coclique containing $2$ in $GK(G)$. If $|G|$ is even, then $\tau(G)$ is the subset of $\pi(G)$ consisting of odd primes not adjacent to $2$ in $GK(G)$.
 
 For a subset $A\subseteq G$, we denote by $\omega(A)$ the set of the orders of elements lying in $A$. If $\omega\subseteq \mathbb N$, then $\mu(\omega)$ is the subset of $\omega$ consisting of elements that are maximal with respect to divisibility. If $r$ is a prime, then $\exp_r(G)$ is the highest power of $r$ lying in $\omega(G)$.

\begin{lemma}\label{l:str}
Let $G$ be a finite group such that $t(2,G)\geq 2$ and $t(G)\geq3$. Then the following hold. 

\begin{enumerate}
\item If $K$ is the solvable radical of $G$, then $S\leq \overline G=G/K\leq \Aut S,$ where $S$ is a nonabelian simple group.

\item If $\rho$ is a coclique in $GK(G)$ and $|\rho|\geq 3$, then at most one prime of $\rho$ divides $|K|\cdot|\overline{G}/S|$. In particular, $t(S)\geq t(G)-1$.

\item $\tau(G)\cap \pi(\overline G/S)=\varnothing$ and either $\tau(G)\cap \pi(K)=\varnothing$, or Sylow $2$-subgroups of $G$ are generalized quaternion and $S=A_7$ or $L_2(q)$ with $q$ odd. 
\end{enumerate}

\end{lemma}

\begin{proof}  See \cite{05Vas.t} and \cite[Lemma 6]{09VasGor.t}. 
\end{proof}

The next lemmas are concerned with the spectra and prime graphs of almost simple groups  with socle $^2G_2(3^\alpha)$ or $L_2(p^\alpha)$. It is well known that $\Aut(^2G_2(3^\alpha))={}^2G_2(3^\alpha)\rtimes \langle\varphi_0\rangle$, where $|\varphi_0|=\alpha$, while  $\Aut(L_2(p^\alpha))=PGL_2(p^\alpha)\rtimes \langle\varphi_0\rangle$, where $|\varphi_0|=\alpha$ (see, for example, \cite[Theorem 2.5.12]{98GorLySol}). In either case, the elements of $\langle \varphi_0\rangle$ are referred to as the (standard) field automorphisms of the corresponding simple group ($\langle \varphi_0\rangle=\Phi_L$ in notation of \cite[Definition 2.5.10]{98GorLySol}). Since $|PGL_2(q):PSL_2(q)|\leq 2$, almost simple groups having abelian Sylow 2-subgroups are extensions by field automorphisms.


\begin{lemma} \label{l:spec} 
~

\begin{enumerate}
\item Let $L={}^2G_2(q)$, where $q=3^\alpha$. If $\alpha>1$, then $$\mu(L)=\{6, 9, q-1, (q+1)/2, q-\sqrt{3q}+1, q+\sqrt{3q}+1\},$$ $t(L)=5$, $\tau(L)=\pi(q-\sqrt{3q}+1)\cup \pi(q+\sqrt{3q}+1)$. If $\alpha=1$, then $\mu(L)=\{6,9,7\}$.
\item Let $L=L_2(q)$, where $q=2^\alpha$. If $\alpha>1$, then $\mu(L)=\{2,q-1,q+1\}$, $t(L)=3$, $\tau(L)=\pi(q-1)\cup \pi(q+1)$. If $\alpha=1$, then $\mu(L)=\{2,3\}$. 
\item Let $L=L_2(q)$, where $q=p^\alpha \equiv \varepsilon\pmod 4$ for $\varepsilon\in
\{+1,-1\}$. If $q>3$, then $\mu(L)=\{p,(q-1)/2,(q+1)/2\}$, $t(L)=3$, $\tau(L)=\{p\}\cup \pi((q+\varepsilon)/2)$. If $q=3$, then $\mu(L)=\{2,3\}$.
\item $\mu(J_1)=\{6,7, 10,11, 15,19\}$.
\end{enumerate}
\end{lemma}

\begin{proof} The assertions about $t(2,L)$ and $\tau(L)$ follow from the assertion about $\mu(L)$, so it suffices to verify the latter. 
The spectrum of $L_2(q)$ is well known (see, for example, \cite[Haupsatz 8.27]{67Hup}). See \cite[Lemma 4]{93BrShi} for (a) and \cite{85Atlas} for (d).
\end{proof}

\begin{lemma}\label{l:aut}
Let $X\in\{L_2,{}^2G_2\}$, $q=p^\alpha>3$ and $L=X(q)$. Suppose that $H=L\rtimes \langle \varphi\rangle$, where $\varphi\in\langle \varphi_0\rangle$ and $|\varphi|=\beta$. Then the following hold:
\begin{enumerate}
 \item $\omega(H)=\bigcup_{d\mid \beta}d\cdot\omega(X(q^{1/d}))$;
 \item $\exp_p(H)=\exp_p(L)(\beta)_p$ and $\exp_p(L)\beta$ is the only number in $\mu(H)$ divisible by $\exp_p(H)$; in particular, $H$ is uniquely determined by $\omega(H)$;
 \item If $r\in\pi(L)$ and $r\neq 2,p$, then $\exp_r(H)=\exp_r(L)$.
\end{enumerate}
\end{lemma}

\begin{proof} 
(a) This  follows from  \cite[Corollary 13]{06Zav.t} (cf. \cite[Corollary 14]{06Zav.t}). 

(b) This follows from (a) and Lemma \ref{l:spec}.

(c) Observe that $\exp_r(X(q))=(q^f-1)_r$, where $f=2$ if $X=L_2$ and $f=6$ if $X={}^2G_2$. Suppose that $\exp_r(H)>\exp_r(L)$. Then there is $d>1$ dividing $\beta$ such that $d$ is a power of $r$ and $d(q_0^f-1)_r>(q^f-1)_r$, where $q_0=q^{1/d}$. Since $(d,r-1)=1$, if $q_0^f\not\equiv 1\pmod r$, then $q^f\not\equiv 1\pmod r$. 
So $r$ divides $q_0^f-1$ and we have $(q^f-1)_r=d(q_0^f-1)_r$ by Lemma \ref{l:r-parts}.
\end{proof}

The next lemma is proved within the proof of \cite[Corollary 13]{06Zav.t}.
This is a particular case of the so-called Shintani correspondence.

\begin{lemma}\label{l:shin}
Let $\varphi$ be a field automorphism of $SL_n(q)$ of order $k$, $g\in SL_n(q)$ and $\varphi g$ an element of $SL_n(q)\rtimes \langle \varphi\rangle$. Then $(\varphi g)^k$ is conjugate over $\overline{\mathbb F}_q$ to an element of $SL_n(q^{1/k})$. Conversely, every element of  $SL_n(q^{1/k})$ is conjugate over $\overline{\mathbb F}_q$ to an element of the form $(\varphi g)^k$.
\end{lemma}

\begin{lemma}\label{l:indg2}
Let $L={}^2G_2(q)$, where $q=3^\alpha>3$, and $L\leq H\leq\Aut L$. Then $t(2,H)=3$ and $t(H)\in\{4,5\}$.
Furthermore, if $r_6^\varepsilon\in R_{6\alpha}(3)\cap\pi(q+\varepsilon\sqrt{3q}+1)$ for $\varepsilon \in
\{+,-\}$ and $r_i\in R_{i\alpha}(3)$ for $i=1,2$, then all $r_1$, $r_2$, $r_6^+$, $r_6^-$ exist and the following hold:
\begin{enumerate}
\item  $\{2,r_6^+,r_6^-\}$, $\{3,r_1, r_6^+,r_6^-\}$, and $\{r_1,r_2,r_6^+,r_6^-\}$ are cocliques in $GK(H)$;
\item  $r_6^+$, $r_6^-$ have no common neighbours in $GK(H)$;
\item if $3\not\in\pi(H/L)$, then $\{3,r_1,r_2,r_6^+,r_6^-\}$ is a coclique in $GK(H)$ and $t(H)=5$.
\end{enumerate}
\end{lemma}

\begin{proof}
The claim about $t(2,H)$ and $t(H)$ is proved in \cite[Theorem 3]{23Gre.cor}, a corrected version of \cite[Theorem 3]{23Gre.t}.

The sets  $R_{\alpha}(3)$, $R_{2\alpha}(3)$ and $R_{6\alpha}(3)\cap\pi(q+\varepsilon\sqrt{3q}+1)$ are not empty by Lemmas \ref{l:bz} and \ref{l:bzsr}, respectively. All the vertex sets  listed in the lemma are cocliques in $GK(L)$ by Lemma \ref{l:spec}, so we need to show that they remain cocliques in $GK(H)$. 

Let $\rho=\{r_1,r_2, r_6^+,r_6^-\}$. If $r\in \rho$, then $r\geq \alpha+1$ and so $r\not\in\pi(H/L)$. It follows that $\rho$ and  $\{2,r_6^+,r_6^-\}$ are cocliques in $GK(H)$, and if $3\not\in\pi(H/L)$, then $\rho\cup\{3\}$ is also a coclique. 

For every $d\in\pi(\alpha)$, we have $\pi({}^2G_2(q^{1/d}))\subseteq\{3\}\cup \pi(3^{6\alpha/d}-1)$, and so $r_6^+$, $r_6^-$ are adjacent in $GK(H)$ only to those vertices to which they were adjacent in $GK(L)$. In particular, (b) holds. 

It remains to show that $3$ and $r_1$ are not adjacent in $GK(H)$ when $3\in\pi(H/L)$. By Lemmas \ref{l:spec} and \ref{l:aut}, if $r_1$ is adjacent to $3$ in $GK(H)$, then $r_1\in \pi({}^2G_2(q^{1/3}))$. Since $$\pi({}^2G_2(q^{1/3}))=\{3\}\cup \pi((3^{\alpha/3}-1)(q+1)$$ 
and $r_1\not\in \pi(3^{\alpha/3}-1)$, the claim follows. 
\end{proof}

\begin{lemma}\label{l:indl2_2}
Let $L=L_2(q)$, where $q=2^\alpha$, $\alpha\geq 4$, $L\leq H\leq\Aut L$ and $|H/L|$ is odd. Then $t(2,H)=t(H)=3$. Furthermore, if $r_i\in R_{i\alpha}(2)$, $i=1,2$, when $\alpha\neq 6$, and $r_1=7$, $r_2=13$ when $\alpha=6$, then $r_1$ and $r_2$ exist and the following hold:
\begin{enumerate}
 \item $\{2,r_1, r_2\}$ is a coclique in $GK(H)$;
 \item  $r_1$ and $r_2$ are adjacent in $GK(H)$ only to divisors of $q-1$ and $q+1$, respectively; in particular, they has no common neighbours in $GK(H)$.
\end{enumerate}
\end{lemma}

\begin{proof}
The sets $R_{\alpha}(2)$ and $R_{2\alpha}(2)$ are not empty by Lemma \ref{l:bz}. It follows from Lemma \ref{l:spec}, that  $\{2,r_1, r_2\}$ is a coclique in $GK(L)$, so we may assume that $H>L$. If $\alpha=6$, then $\mu(H)=\{6, 63, 65, 9, 15\}$, and the claim follows.

Let $\alpha\neq 6$. Since $r_1$, $r_2$ are larger then $\alpha$, they do not divide $|H/L|$, so $\{2,r_1, r_2\}$ is a coclique in $GK(H)$. For every $d\in\pi(\alpha)$, we have $\pi({}L_2(q^{1/d}))\subseteq\{2\}\cup \pi(2^{2\alpha/d}-1)$. If $d$ is odd, then $(2\alpha/d,\alpha)<\alpha$, and so $r_1$, $r_2$ are adjacent in $GK(H)$ only to those vertices to which they were adjacent in $GK(L)$.

By the above, we see that $t(H)\geq 3$ and $t(2,H)\geq 3$. By Lemma \ref{l:str}(c), it follows that $\tau(H)\subseteq \tau(L)$ and so $t(2,H)\leq t(2,L)=3$. If $r,s\in\pi(H/L)$ and $r\neq s$, then $rs, 2r\in\omega(H)$ and there is no a coclique of size $3$ in $GK(L)$ consisting of odd primes, so $t(H)<4$. 
\end{proof}

The proof of the next lemma is similar to that of Lemma \ref{l:indl2_2}.

\begin{lemma}\label{l:indl2_3}
Let $L=L_2(q)$, where $q=3^\alpha$, $\alpha\geq 3$ is odd, $L\leq H\leq\Aut L$ and $|H/L|$ is odd. Then $t(H)=3$ and $t(2,H)\in\{2,3\}$. Furthermore, if $r_i\in R_{i\alpha}(3)$ for $i=1,2$, then $r_1$ and $r_2$ exist and the following holds:
\begin{enumerate}
\item  $\{2,r_1\}$ and $\{3,r_1, r_2\}$ are cocliques in $GK(H)$;
\item $r_1$ and $r_2$ are adjacent in $GK(H)$ only to divisors of $(q-1)/2$ and $(q+1)/2$, respectively;
\item if $3$ does not divide $|H/L|$, then $\{2,3,r_1\}$ is a coclique in $GK(H)$.
\end{enumerate}
\end{lemma}

We conclude with a series of lemmas related to element orders arising in extensions of $p$\nobreakdash-groups.

\begin{lemma}\label{l:ReeRep}
Let $L={}^2G_2(q)$, where $q>3$, and  let $g\in L$ be an $r$-element for a prime~$r\neq 3$. If $L$ acts faithfully on a $p$-group $V$ for some prime $p$, then the coset $Vg$ of the natural semidirect product $V\rtimes L$ contains an element of order~$p|g|$.
\end{lemma}

\begin{proof}
See, for example, \cite[Lemma~3.8]{25LMVW}.
\end{proof}

\begin{lemma}\label{l:frob}
Let $L=L_2(q)$, where $q>3$ is a power of a prime $p$. If $L$ acts faithfully on a $r$-group $V$ for some prime $r\neq p$, then the natural semidirect product $V\rtimes L$ contains an element of order~$r(q-1)/(2,q-1)$.
\end{lemma}

\begin{proof}
The Borel subgroup of $L$ is a Frobenius group with kernel of order $q$ and cyclic complement of order $(q-1)/(2,q-1)$. Applying \cite[Lemma 1]{97Maz.t} completes the proof. 
\end{proof}

\begin{lemma}\label{l:split}
Let $G$ have a normal $r$-subgroup $K$ such that $L=G/K$ is nonabelian simple and $\overline K=K/\Phi(K)$. 
Then either $rs\in\omega(G)$ for all $s\in\pi(L)$, $s\neq r$, or conjugation by elements of $G$ induces a faithful action of $L$ on $\overline K$ and $\omega(\overline K\rtimes L)\subseteq \omega(G)$.
\end{lemma}

\begin{proof}
The group $L\simeq (G/\Phi(K))/\overline K$ acts on $\overline K$ since $\overline K$ is abelian and  
$\omega(\overline K\rtimes L)\subseteq \omega(G)$ by \cite[Lemma 10]{99ZavMaz.t}. If this action is not faithfull, then $L$ centralizes $\overline K$ and hence $rs\in\omega(G)$ for all $s\in\pi(L)$, $s\neq r$.
\end{proof}

\begin{lemma}\label{l:ext}
Let $\rho:G\rightarrow GL(V)$ be a representation of a group $G$ over a field of positive characteristic $p$. The coset $Vg$ of the corresponding semidirect product $V\rtimes G$ contains an element of order $p|g|$ if and only if the Jordan form of $g\rho$ includes the block $J_d(1)$, where $d=|g|_p$.
\end{lemma}

\begin{proof}
 See, for example, \cite[Lemma 1.12]{25GrVas.t}.
\end{proof}

Given a positive integer $k$ and $A_1,\dots, A_k\in GL_n(q)$, let
\begin{equation*}
M(A_1,\dots, A_k)=
\begin{pmatrix}
0&0&\dots&0&A_k\\
A_1&0&\dots&0&0\\
0&A_2&\dots&0&0\\
\dots&\dots&\dots&\dots&\dots\\
0&0&\dots&A_{k-1}&0\\
\end{pmatrix}. 
\end{equation*}

\begin{lemma}\label{l:jform}
Let $q$ be a power of a prime $p$ and $k$ a positive integer, $A_1,\dots, A_k\in GL_n(q)$, $M=M(A_1,\dots,A_k)$, $B=A_kA_{k-1}\dots A_2A_1$, $t=(k)_p$, and $s=(k)_{p'}$.
The Jordan form of $B$ includes the Jordan block $J_l(\lambda)$ if and only if the Jordan form of $M$ includes the Jordan block $J_{lt}(\mu)$ for every $\mu$ such that $\mu^k=\lambda$.
\end{lemma}

\begin{proof}  Multiplying $M-xE$ by invertible matrices, we can  obtain a matrix of the form $\diag(E,\dots,E, B-x^kE)$. So  if $f_1(y)$, \dots, $f_m(y)$ are invariant divisors of $B-yE$, then $f_1(x^k)$, \dots, $f_m(x^k)$ are invariant divisors of $M-xE$. If we replace every Jordan block  $J_l(\lambda)$ of $B$ by $s$ Jordan blocks $J_{lt}(\mu)$, where $\mu$ runs over all $k$th roots of $\lambda$, then the elementary divisors of the resulting matrix are $f_1(x^k)$, \dots, $f_m(x^k)$, so the claim follows.
\end{proof}

\section{Recognizable groups}\label{s:rec}

In this section, we prove Theorem \ref{t:rec}. So let $L={}^2G_2(q)$, where $q=3^\alpha$, $\alpha\geq 3$ is odd, or $L=L_2(q)$, where $q=2^\alpha$, $\alpha\geq 4$, or $q=3^\alpha$, $\alpha\geq 3$ is odd, and $H$ is an almost simple group with socle $L$ such that $\beta=|H:L|$ is odd. As we mentioned, $\beta$ divides $\alpha$.  We may assume that $L\neq L_2(2^4)$ since $L$ is recognizable and $H=L$ in this case.

Suppose that $G$ is a finite group such that $\omega(G)=\omega(H)$. Then $4\not\in\omega(G)$, and $t(G)\geq 3$, $t(2,G)\geq 2$ by Lemmas \ref{l:indg2}--\ref{l:indl2_3}. Applying Lemma \ref{l:str}, we conclude that $$S\leq \overline G=G/K\leq \Aut S,$$ where $S$ is a nonabelian simple group 
in Lemma \ref{l:WalSimple}, $t(S)\geq t(L)-1$ and $\tau(G)\cap(\pi(K)\cup\pi(\overline G)/S)=\varnothing$. In particular, 
$\tau(G)\subseteq \tau(S)$ and $t(2,G)\leq t(2,S)$. 
Also $|K|$ and $|\overline G/S|$ are odd by Lemma \ref{l:Walter}. 
Our aim is to prove that $G\simeq H$. In view of Lemma \ref{l:aut}(b) and the fact that $|\overline G/S|$ is odd, it is sufficient to prove that $S\simeq L$ and $K=1$.

\textbf{1.} Let $L={}^2G_2(q)$ and let $r_1$, $r_2$, $r_6^+$ and $r_6^-$ be as in Lemma \ref{l:indg2}. Since $r_6^+, r_6^-\in\tau(H)$, we have $r_6^+, r_6^-\in\tau(S)\cap R_6(q)$.

Suppose that $S=J_1$. Then $\tau(S)=\{7,11,19\}$. Since $e(11,3)=5$, $e(7,3)=6$ and $e(19,3)=18$, it follows that $11\not\in R_6(q)$, $7\in R_6(q)$ if and only if $(\alpha)_3=3$, while $19\in R_6(q)$ if and only if $(\alpha)_3=9$, a contradiction. 

Suppose that $S=L_2(u)$, where $u>3$ is a power of $v$. Then $t(S)=3$. Since $\{3,r_1,r_6^+,r_6^-\}$ is a coclique in $GK(G)$ and $3\in\pi(S)$, it follows that 
$r_1\in\pi(K)\cup\pi(\overline G/S)$. Then $3\not\in \pi(K)\cup\pi(\overline G/S)$, and, therefore, $\exp_3(H)=9(\beta)_3=\exp_3(S)$. 

On the other hand, $\{r_2, r_6^+, r_6^-\}$ and $\{2,r_6^+,r_6^-\}$ are cocliques in $GK(S)$. Since every coclique of size $3$ of $GK(S)$ includes $v$ and $r_2>3$, it follows that $v\neq 2,3$. Then every coclique of size $3$ of $GK(S)$ containing $2$ has the form $\{2,v,r\}$, where $r\in\pi(u+\varepsilon)$ and $u\equiv \varepsilon\pmod 4$. Hence $v=r_6^\epsilon$ for some $\epsilon$, $r_6^{-\epsilon}\in \pi(u+\varepsilon)$, while $3, r_2\in \pi(u-\varepsilon)$.  Hence $\exp_3(H)=\exp_3(S)=(u-\varepsilon)_3$ and $\exp_3(H)r_2\in\omega(G)$. By Lemma \ref{l:aut}, this implies that $r_2$ divides $\beta$. This is a contradiction since $r_2>\alpha$.

Thus $S={}^2G_2(3^{\alpha_1})$ for some odd $\alpha_1\geq 3$. Since $r_6^+\in \pi(S)\cap R_{6\alpha}(3)$, it follows that $\alpha$ divides $\alpha_1$. If $\alpha_1>\alpha$, then $r=r_{6\alpha_1}(3)\in\pi(S)\setminus\pi(L)$, and hence $r$ divides $\beta$, contradicting the fact  that $r>\alpha$. Therefore $S=L$.  

Suppose that $K\neq 1$. Then $O^{r}(K)\neq K$ for some $r$. Applying Lemma \ref{l:split} to $K/O^{r}(K)$ and then Lemma \ref{l:ReeRep}, we conclude that $rr_6^+$, $rr_6^-\in\omega(H)$. But $r_6^+$ and $r_6^-$ have no common neighbours in $GK(H)$ by Lemma \ref{l:indg2}, a contradiction.

\textbf{2.} Let $L=L_2(q)$, where $q=2^\alpha\geq 32$, and let $r_i\in R_{i\alpha}(2)$ for $i=1,2$ if $\alpha\neq 6$, and $r_1=7$, $r_2=13$ if $\alpha=6$.  Then $r_i\in\tau(H)$ by Lemma \ref{l:indl2_2}. Note that $r_i\geq i\alpha+1$. 
By Lemma \ref{l:aut} every $a$ such that $2a\in\omega(H)$ must divide $\beta$.

Suppose that $S=J_1$. Then $10, 6\in\omega(H)$, whence $3,5\in\pi(\beta)$ and so $\beta\geq 15$. It follows that $r_2\geq 31$, contrary to the fact that $r\in \tau(S)$.

Suppose that $S={}^2G_2(u)$, where $u=3^\alpha_1>3$. Then $3$, $(u-1)/2$ and $(u+1)/4$ divide $\beta$, and hence $\beta\geq 3(u^2-1)/8$. It follows that $r_2\geq 3(u^2-1)/4+1$. On the other hand, $r_2\in\tau(S)$, and so $r\leq u+\sqrt{3u}+1$. Thus $3(u^2-1)\leq 4(u+\sqrt{3u})$, which is impossible for $u\geq 27$. 

Suppose that $S=L_2(u)$, where $u=v^{\alpha_1}$ and $u\equiv \varepsilon\pmod 4$ for $\varepsilon\in\{+1,-1\}$. Then $(u-\varepsilon)/4$ divides $\beta$. Let $\beta=c(u-\varepsilon)/4$. One of $r_1$ and $r_2$ is equal to $v$, while another, denoted by $s$, divides $(u+\varepsilon)/2$. On the other hand, each $r_i$ is of the form $k\beta+1$, where $k$ is even as $\beta$ is odd. 
So $v=k_1c(u-\varepsilon)/4+1$ and $(u+\varepsilon)/2\geq k_2c(u-\varepsilon)/4+1$. 
The equality yields $u=v$ and $k_1c\leq 4$. The inequality implies that $k_2=2$, $c=1$, $\varepsilon=+1$, $u=4\beta+1$ and $s=2\beta+1$. Both $2\beta+1$ and $4\beta+1$ are primes larger then $3$, and hence $3$ divides $\beta$. 

If $\alpha\neq 6$ and both $r_{\alpha/3}(2)$, $r_{2\alpha/3}(2)$ exist, then they lie in $\tau(H)$ in view of Lemma \ref{l:another}, so one of them divides $v$, a contradiction. 

If $\alpha=6$, then $\beta=3$, $v=13$ and $5\in\tau(H)\setminus\pi(S)$. If $\alpha=9$, then $\beta=3$, $v=13$, or $\beta=9$, $v=37$, and $r_1=73\not\in\pi(S)$. Finally, if $\alpha=18$, then again $v=13$ or $v=37$ and $r_2=109\not\in\pi(S)$.

Thus $S=L_2(2^{\alpha_1})$ for some $\alpha_1\geq2$. Since $r_{2\alpha}(2)\in\pi(S)$, we see that $\alpha$ divides $\alpha_1$, in particular, $\alpha_1\geq 5$. If $\alpha_1>\alpha$, then $r=r_{2\alpha_1}(2)\in\pi(S)\setminus \pi(L)$, which yields $r\in\pi(\beta)$. This is a contradiction because $r>\alpha$. Hence $S=L$.

Suppose that $K\neq 1$ and let $O^{r}(K)\neq K$ for some $r$. Applying Lemmas \ref{l:split} and \ref{l:frob}, we derive that $rr_1\in\omega(G)$. Then $r$ divides $q-1$ by Lemma \ref{l:indl2_2}. By Lemma \ref{l:aut}, we  have $\exp_r(H)=\exp_r(L)=(q-1)_r$. Another application of  Lemmas \ref{l:split} and \ref{l:frob} gives that either $rr_2\in\omega(G)$, which contradicts Lemma \ref{l:indl2_2}(b), or $r(q-1)_r\in\omega(G)\setminus\omega(H)$. Thus $K=1$. 

\textbf{ 3.} Let $L=L_2(q)$, where $q=3^\alpha$, $\alpha\geq 3$ is odd, and let $r_i\in R_{i\alpha}(3)$. Recall that we assume that $3\not\in\pi(H/L)$, so $3, r_1\in\tau(H)$ by Lemma \ref{l:indl2_3} and $\exp_3(H)=3$.  In particular, $S\neq J_1$, $^2G_2(q)$.

Suppose that $S=L_2(u)$, where $u=v^{\alpha_1}>3$, and assume that $v\neq 3$. Let $u\equiv \epsilon\pmod 3$ for $\epsilon\in\{1,-1\}$. Then $(u-\epsilon)/(2,u-1)$ is divisible by $3$ and lies in $\omega(H)$. By Lemma \ref{l:aut}, this number divides $3\beta$. Let $\beta=c(u-\epsilon)/(3(2,v-1))$.

Let $v=2$. Then $r_1$ divides $u+\epsilon$ and let $r_1=(u+\epsilon)/b$. Then $$(u+\epsilon)/b=k\alpha+1=kc\frac{\alpha}{\beta}(u-\epsilon)/3+1.$$ Note that $b$ is odd and so it is easy to see that $b=1$. If $kc\alpha/\beta\geq 4$, then $u=4$ and $r_1=5$ but $5\in R_4(3)$. Hence $k=2$, $c=1$, $\alpha=\beta$ and $u=-5\epsilon+3$. It follows that $u=8$ and $9\in\omega(H)$, a contradiction.

Let $v\geq 5$. Since $\{2,3,r_1\}$ is a coclique, we have $r_1=v$. Then $$v=k\alpha+1=kc\frac{\alpha}{\beta}(u-\epsilon)/6+1.$$ Since $2(v^2-1)/3+1>v$ and $4(v-1)/3>v$, it follows that $u=v$ and $kc\alpha/\beta\leq 6$. Now it is easy to see that either $kc\alpha/\beta=4$ and $r_1=v=5$, which is impossible, or $kc\alpha/\beta=6$ and $\epsilon=1$. Note that $3$ is a square modulo $v$ since $e(v,3)=\alpha$ is odd and $v$ is a square modulo $3$ as $3$ divides $v-1$ . By the law of quadratic reciprocity, we have $1=(-1)^{(3-1)(v-1)/4}$, whence $(v-1)/2$ is even and $6\in\omega(S)$, a contradiction.

Thus $S=L_2(3^{\alpha_1})$. Since $r_1\in \pi(S)$, it follows that $\alpha$ divides $2\alpha_1$, and so $\alpha$ divides $\alpha_1$. If $\alpha_1>\alpha$, then $r=r_{2\alpha_1}(3)\in\pi(S)\setminus\pi(L)$, contrary to the fact that $r>\alpha$. Hence $S=L$. 

Suppose that $K\neq 1$ and let $O^{r}(K)\neq K$ for some $r$. 
By Lemma \ref{l:split}, either $rs\in\omega(G)$ for all $s\in\pi(L)$, $s\neq r$, or we may assume that $K$ is an $r$-group and $L$ acts on $K$ faithfully. In the former case, $rr_1\in\omega(G)$, whence $r\neq r_2$ and so $rr_2\in\omega(G)$, a contradiction. If $r=3$, then $6\in\omega(G)$ since $L$ contains a noncyclic group of order $4$. So $r\neq 3$. Then $rr_1\in\omega(G)$ by Lemma \ref{l:frob}. By Lemma \ref{l:indl2_3}, it follows that $r$ divides $(q-1)/2$. Once again applying Lemma \ref{l:frob}, we see that $r(q-1)/2\in\omega(G)$. However, $d(q^{1/d}-1)/2<(q-1)/2$ for every $d\geq 3$ and, therefore, $(q-1)/2\in\mu(H)$. The proof of Theorem \ref{t:rec} is complete.

 \section{Unrecognizable groups in characteristic $3$} \label{s:char3}

In this section we construct a group $G=U\rtimes H_0$ whose existence is asserted in Theorem \ref{t:L23}.

Let $q=3^\alpha$, where $\alpha$ is odd and divisible by $3$. Suppose that $q=q_0^{3m}$ for some positive integer $m$ and let $\psi$ be the field automorphism of order $3m$ of $SL_2(q)$ mapping $(a_{ij})$ to $(a_{ij}^{q_0})$. The automorphism $\psi$ induces an automorphism of $L=L_2(q)$ which is denoted by the same letter. In notation of Theorem \ref{t:L23}, we have $H=L\rtimes \langle \psi\rangle$ and $H_0=L\rtimes \langle \varphi\rangle$, where $\varphi=\psi^3$. 

Let $V$ be the natural $SL_2(q)$-module and $W=V\otimes V^{\psi^{l}}$, where $l=(m)_{3'}$ and $g\in SL_2(q)$ acts on  $V^{\psi^{l}}$ as $g^{\psi^l}$ acts on $V$. Then $W$ can be regarded as $L$-module and let $\rho:L\rightarrow GL_4(q)$ be the corresponding representation.

\begin{lemma}\label{l:W}
Let $g\in L$.  If $|g|\neq 3$ and $\lambda$ is an~eigenvalue of a preimage of $g$ in $SL_2(q)$, then the eigenvalues of $\rho(g)$ are $\lambda^{\pm(q_0^l-1)}$, $\lambda^{\pm(q_0^l+1)}$; in particular, $g$ has a nontrivial fixed point in $W$ if and only if $|g|$ divides $(q_0^l-1)/2$ or $(q_0^l+1)/2$. If $|g|=3$, then $\rho(g)\sim J_3(1)\oplus J_1(1)$.
\end{lemma}

\begin{proof}
The first claim follows from the fact that $\psi^{l}$ maps $(a_{ij})$ to $(a_{ij}^{q_0^l})$ , and the second one  from the fact that $J_2(1)\otimes J_2(1)\sim J_3(1)\oplus J_1(1)$.
\end{proof}

We define a representation $\eta: L\rtimes \langle \varphi\rangle\rightarrow 
GL_{4m}(q)$ by
$$\eta(g)=\diag(\rho(g), \rho(g^\varphi),\dots, \rho(g^{\varphi^{m-1}})), \eta(\varphi)=M(E,\dots, E).$$
Since $\eta(\varphi)^{-1}\eta(g)\eta(\varphi)=\eta(g^\varphi)$, this is indeed a representation. Let  $U$ be the corresponding module and  $$G=U\rtimes(L\rtimes \langle \varphi\rangle).$$ 

\begin{lemma}\label{l:main}
$\omega(G)=\omega(H)$, where $H=L\rtimes \langle \psi\rangle$. 
\end{lemma}

\begin{proof}
We first compute $\omega(G)$. It is clear that $\omega(G)=\bigcup_{1\leq i\leq m}\omega(\varphi^iLU)$ and $\omega(\varphi^iLU)=\omega(\varphi^iL)\cup 3\cdot\omega_i$ for some $\omega_i\subseteq \omega(\varphi^iL)$.  We claim that  
\begin{equation}\label{e:main}
\mu(\omega_i)\subseteq \{3k,  k(q_0^{s}\pm 1)/2\}\subseteq \omega_i,
\end{equation}
where $k=|\varphi^i|$ and $s=(m/k)_{3'}$. If $\langle \varphi^i\rangle =\langle \varphi^{j}\rangle$, then $\omega(\varphi^iLU)=\omega(\varphi^{j}LU)$, so we may assume that $i$ divides $m$.

Set $\phi=\varphi^i$. The module $U$ is a sum of $\phi$-invariant subspaces $U_0$, \dots, $U_{i-1}$, and $\phi g$ acts on $U_j$ as $\phi g^{\varphi^j}$ acts on $U_0$. So $\omega(\phi LU)=\omega(\phi LU_0)$, where the last coset is a coset in $U_0\rtimes  (L\rtimes \langle \phi\rangle)$. Let $\eta_0=\eta|_{U_0}$. We may assume that 
\begin{equation*} M=\eta_0(\phi g)=M(\rho(g), \rho(g^\phi),\dots, \rho(g^{\phi^{k-1}})).\end{equation*}

Rewrite $|\phi g|$ as $k|h|$, where $h=(\phi g)^k$. By Lemma \ref{l:ext}, the coset $\phi gU_0$ contains an element of order $3k|h|$ if and only if the Jordan form of $M$ includes the block $J_d(1)$, where $d=(k)_3|h|_3$. By Lemma \ref{l:jform}, this is the case if and only if the Jordan form of $$\rho(g^{\phi^{k-1}}\dots g^\phi g)=\rho((\phi g)^k)=\rho(h)$$ includes the unipotent Jordan block of size $|h|_3$.

If $|h|=3$, then $\rho(h)\sim J_3(1)\oplus J_1(1)$ by Lemma \ref{l:W}, and so $3k\in\omega_i$. 

Suppose that $h$ is semisimple. By Lemma \ref{l:W},  the element $h$ has a nontrivial fixed point in $W$ if and only if $|h|$ divides $(q_0^l\pm 1)/2$. On the other hand, by Lemma \ref{l:shin}, a~preimage of $h$ in $SL_2(q)$ is conjugate to an element of $SL_2(q_0^{3m/k})$. 

Observe that $(q_0^l-\varepsilon)/2$ is coprime to $(q_0^{3m/k}+\varepsilon)/2$ and $(q_0^l-\varepsilon, q_0^{3m/k}-\varepsilon)=q_0^{s}-\varepsilon$, where $s=(l,3m/k)$. 
Since $l=(m)_{3'}$, we have $s=(m/k)_{3'}$. So every $a\in \omega_i$ arising in such way divides $k(q_0^{s}\pm 1)/2$. Conversely, by Lemma \ref{l:shin}, for every $\varepsilon=\pm 1$, there is $g\in L$ such that 
$|h|$ is exactly $(q_0^{s}-\varepsilon)/2$, and therefore $k(q_0^{s}\pm 1)/2\in\omega_i$. 

Now we are ready to prove that $\omega(G)=\omega(H)$. 
Recall that $$\omega(H)=\bigcup_{d|3m}d\cdot \omega(L_2(q_0^{3m/d})).$$
To show that $\omega(G)\subseteq \omega(H)$, it suffices to check that $3\cdot \omega_i\subseteq \omega(H)$ for every $i$, and we use \eqref{e:main}. It is clear that $9k\in\omega(H)$. If we take $d=3(m)_3(k)_{3'}$, then $3m/d=s$.  Since $3k$ divides $3(m)_3(k)_{3'}$, we are done.

Conversely, let $a\in d\cdot \omega(L_2(q_0^{3m/d}))$.  If $d$ divides $m$, then $a\in\omega(L\rtimes \langle\varphi\rangle)$. If $d$ does not divide $m$, then $(d)_3=(3m)_3$, so for $k=d/3$, we have 
$3m/d=(m/k)_{3'}=s$. Thus $a$ divides $9k=3d$ or $3k(q_0^s\pm 1)/2=d(q_0^{3m/d}\pm 1)/2$. This completes the proof.
\end{proof}

Theorem \ref{t:L23} follows from Lemma \ref{l:main}.

\section{Construction of a solvable group}\label{s:solv}


In this section we prove Theorem \ref{t:solv}. Recall that we need to construct a solvable group $G$ such that $\mu(G)=\{p^2,r, 2^tp\}$, where $p$ and $r$ are odd primes such that $r>p$,  $m=e(r,p)$ is even, and $2^t=(m)_2$.

Let $q=p^m$ and let $\varphi$ and $\sigma$ be the automorphisms of $\mathbb F_q$ of orders $2^t$ and $2$, respectively. With some abuse of notation, the field automorphisms of $GL_{2p}(q)$ induced by $\varphi$ and $\sigma$ are denoted by the same letters. 
We construct $G$ as a subgroup of $B_{2p}(q)\rtimes \langle \varphi\rangle$, where $B_{2p}(q)$ is the group of upper triangular matrices of $GL_{2p}(q)$.

We enumerate the rows and columns of matrices in $GL_{2p}(q)$ by $0,1,\dots,2n+1$, where $n=p-1$. Let $W$ be the set of unipotent upper triangular $2p\times 2p$-matrices of the form
$$M(v,u,A,w)=\begin{pmatrix}
                  1&v&w\\
                  0&A&u^\top\\
                  0&0&1\\
                 \end{pmatrix},$$         
where $v,u\in \mathbb F_q^{2n}$, $A=E+\diag(L,N)$,  $L$ and $N$ are nilpotent upper triangular of size $n\times n$, $w\in \mathbb F_q$. It is straightforward to check that 
\begin{equation}\label{e:mult}
M(v,u,A,w)\cdot M(v',u',A',w')=M(vA'+v',u+u'A^\top, AA', w+w'+v(u')^\top).
\end{equation}
In particular, $W$ is closed under multiplication. Also \eqref{e:mult} yields the following property.


\begin{lemma}\label{l:add} 
Let $B,C\in W$ and $D=BC$. If $(i,j)\in \{(0,n+1), (n,2n+1)\}$ or $j=i+1$, then $D_{i,j}=B_{i,j}+C_{i,j}$.
\end{lemma}

\begin{lemma}\label{l:mult} 
 $M(v,u,A,w)^p=E+\Phi(v,u,A)E_{0,2n+1}$, where $$\Phi(v,u,A)=v_1a_1\dots a_{n-1}u_n+v_{n+1}a_{n+1}\dots a_{2n-1}u_{2n},$$  $a_1,\dots,a_{n-1}, 0,a_{n+1},\dots,a_{2n-1}$ are the superdiagonal entries of $A$. 
\end{lemma}

\begin{proof} It follows from \eqref{e:mult} that $$M(v,u, A,w)^k=M(vf_k(A), u(f_k(A))^\top, A^k, kw+vg_k(A)u^\top),$$ where $f_k(x)=1+x+\dots+x^{k-2}+x^{k-1}$ and $g_k(x)=(k-1)+(k-2)x+\dots+x^{k-2}$. 

Observe that $$f_p(x)=\frac{x^{p}-1}{x-1}=(x-1)^{p-1}.$$ Also  $$g_p(x)(x-1)=(x^{p-1}-1)+(x^{p-2}-1)+\dots+(x-1)=f_p(x),$$ whence $g_p(x)=(x-1)^{p-2}$. 

Recall that $A=E+\diag(L,N)$, where $N$ and $L$ are nilpotent upper triangular of size $n\times n$. It is clear that $L^n=N^n=0$, and so $f_p(A)=(A-E)^{p-1}=\diag(L^{p-1}, N^{p-1})=0$, while $A^p=E$. Also $L^{n-1}=a_1\dots a_{n-1}E_{1,n}$, where $a_1,\dots,a_{n-1}$ are superdiagonal entries of $L$, and a similar equality holds for $N^{n-1}$. Hence  
$$g_p(A)=\diag(L^{p-2}, N^{p-2})=a_1\dots a_{n-1}E_{1,n}+a_{n+1}\dots a_{2n-1}E_{n+1,2n},$$
and $vg_p(A)u^\top$ is as stated. 
\end{proof}

Let $U$ be the subgroup of $W$ generated by the following elements (over all $t\in \mathbb F_q$):
\begin{align*}
x(t)&=E+tE_{0,1}+t^\sigma E_{0,n+1},\\
z(t)&=E+tE_{n,2n+1}+t^\sigma E_{2n,2n+1},\\
y_i(t)&=E+t(E_{i,i+1}+E_{2n-i,2n-i+1}), \quad i=1,\dots,n-2,\\ 
y_{n-1}(t)&=E+t(E_{n-1,n}-E_{n+1,n+2}).
\end{align*}

Let $g=M(v,u,A,w)\in U$. By Lemma \ref{l:add}, we have
 $v_{n+1}=v_1^\sigma$, $u_{2n}=u_{n}^\sigma$, $a_{i}=a_{2n-i}$ for 
$i=1,\dots,n-2$ and $a_{n-1}=-a_{n+1}$, where  $a_1,\dots,a_{n-1}, 0,a_{n+1},\dots,a_{2n-1}$ are the superdiagonal entries of $A$.  By Lemma \ref{l:mult}, it follows that $g^p\neq 1$ if and only if $a_1\dots a_{n-1}(v_1u_n-v_1^\sigma u_n^\sigma)\neq 0$. Thus $U$ contains elements of order $p^2$, for example, $x(t)y_1(1)\dots y_{n-1}(1)z(1)$, where $t^\sigma\neq t$, but  $C_U(\sigma)$ does not. Since $x(1)\in C_U(\varphi)$, we conclude that $\mu(U\rtimes \langle \varphi\rangle=\{p^2, 2^tp\}$.

Let $\lambda\in \mathbb F_q$ be an element of order $r$. Since $r$ divides $p^{m/2}+1$, 
it follows that $\lambda^\sigma=\lambda^{-1}$.  A diagonal matrix $h=\diag(\lambda_0,\lambda_1,\dots,\lambda_{2n+1})$, where $\lambda_i=\lambda^{k_i}$, normalizes $U$ if 
\begin{equation}\label{e:norm} \begin{cases}
k_1-k_0=-(k_{n+1}-k_0),\\
k_{2n+1}-k_n=-(k_{2n+1}-k_{2n}),\\
k_{i+1}-k_{i}=k_{2n-i+1}-k_{2n-i}, i=1,\dots,n-1.\\
\end{cases}\end{equation}
And $C_U(h)=1$  if 
\begin{equation}\label{e:centr}\begin{cases}
k_0\not\equiv k_{2n+1} \pmod r,\\
k_0\not\equiv k_i \pmod r, k_{2n+1}\not\equiv k_i \pmod r, i=1,\dots,2n,\\
k_i\not\equiv k_j \pmod r, 1\leq i<j\leq n \text{ or } n+1\leq i<j\leq 2n.\\
\end{cases}\end{equation}
           
It is easily seen that the tuple $(k_0,\dots, k_{5})=(-1, 0, 2,-2, 0,1)$ for $p=3$, or the tuple 
$$(k_0,\dots, k_{2n+1})=(-1, 0, 3, 4, \dots, p-1, 2,-2, 1-p,\dots,-4, -3, 0,1) $$  for $p>3$, satisfies \eqref{e:norm}. Also it satisfies \eqref{e:centr} because $r>p$. Let $h$ be the corresponding diagonal matrix and set $G=(U\rtimes \langle h\rangle)\rtimes \langle \varphi\rangle$. Since $C_U(h)=1$ and $\sigma$ inverts $h$, there is no elements of orders $pr$ or $2r$ in $G$. Thus the spectrum of $G$ is as stated. This establishes Theorems \ref{t:solv} and \ref{t:l28}.

\section*{Acknowledgments}
The general construction of solvable groups in Section~4 grew out of a construction of a~concrete group proposed by ChatGPT (OpenAI) based on the result of \cite{10Zav.t}. ChatGPT also assisted with the language editing of the manuscript.


\end{document}